\documentclass[preprint,12pt,nopreprintline]{elsarticle}
\usepackage[a4paper,textwidth=138mm,textheight=200mm,centering]{geometry}
\usepackage[T1]{fontenc}
\usepackage{lmodern}
\usepackage{amsmath,amssymb,amsthm}
\usepackage{microtype}
\usepackage[hidelinks,pdfencoding=auto]{hyperref}
\hypersetup{pdftitle={The largest values of the interlace polynomial at one},
  pdfsubject={Extremal graph theory and the vertex-nullity interlace polynomial},
  pdfkeywords={interlace polynomial, nonsingular principal submatrix, circle graph}}
\journal{Journal of Combinatorial Theory, Series B}
\newtheorem{theorem}{Theorem}
\newtheorem{corollary}[theorem]{Corollary}
\newtheorem{lemma}[theorem]{Lemma}
\newtheorem{proposition}[theorem]{Proposition}
\newtheorem{conjecture}[theorem]{Conjecture}
\newtheorem{remark}[theorem]{Remark}
\newtheorem{example}[theorem]{Example}
\newcommand{\F}{\mathbb F_2}
\newcommand{\one}{\mathbf 1}
\newcommand{\tr}{\mathsf T}
\DeclareMathOperator{\rk}{rank}
\DeclareMathOperator{\Diag}{Diag}
\DeclareMathOperator{\diag}{diag}
\DeclareMathOperator{\supp}{supp}
\newcommand{\ddoi}[1]{\unskip\newline\mbox{\url{https://doi.org/#1}}}
\begin{document}
\begin{frontmatter}
\title{A proof of the Arratia--Bollob\'as--Sorkin conjecture
		on the interlace polynomial}
\author{Dongxu Li, Qi Yan\footnote{Corresponding author: Qi Yan (yanq@lzu.edu.cn).}\\
	\small School of Mathematics and Statistics, Lanzhou University, P. R. China\\
	\small{\tt Email: lidx2026@lzu.edu.cn; yanq@lzu.edu.cn}\\
}
\hypersetup{pdfauthor={Dongxu Li, Qi Yan}}
\begin{abstract}
For a simple graph \(G\) of order \(n\), the value \(q_G(1)\) of its
interlace polynomial counts the nonsingular principal submatrices of
its adjacency matrix over the field of two elements. We prove that
the values of \(q_G(1)\) greater than \(2^n/3\) are precisely
\((2^n+2^{n-r})/{3}\)
for odd \(r\) with \(1\le r\le n\). This proves a conjecture posed by Arratia, Bollob\'as and Sorkin
[J. Combin. Theory Ser. B 92 (2004)
199--233] and establishes the sharp stabilization threshold
\(n=2k-1\) for the \(k\) largest normalized values. We characterize all graphs attaining these values
and show that every value is attained by a circle graph. Our proof
expresses the normalized count \(2^{-n}q_G(1)\) as an average over
graphs of even vertex degrees. For every \(s\ge3\), the cycle \(C_s\)
uniquely maximizes the number of nonsingular diagonal completions among
graphs of order \(s\) in this class. Pairing terms in the average
yields the required gap below this maximum.
\end{abstract}
\begin{keyword}
Interlace polynomial \sep principal submatrix \sep binary rank
\sep circle graph \sep Euler circuit
\MSC[2020] 05C31 \sep 05C50 \sep 05C45
\end{keyword}
\end{frontmatter}

\section{Introduction}\label{sec:intro}

Let \(G\) be a simple graph on \(n\ge1\) vertices with adjacency
matrix \(A(G)\) over \(\F\). Choose a subset of its vertices uniformly
at random. Let \(p(G)\) be the probability that the adjacency matrix
of the induced subgraph is nonsingular, counting the empty matrix
as nonsingular. Then
\[
p(G)=2^{-n}q_G(1),
\]
where \(q_G\) is the vertex-nullity interlace polynomial of \(G\). For circle
graphs this is the probability that independent uniform choices of
transitions in an associated digraph give a single Euler circuit
\cite[Theorem~24]{ABS}. Early enumerations of Euler circuits
exhibited striking gaps among the largest counts
\cite[Table~6]{ABCS}.

Arratia, Bollob\'as and Sorkin \cite[Propositions~51 and~52]{ABS}
proved that the two largest distinct probabilities for \(n\ge3\) are
\(1/2\) and \(3/8\). They proposed the following generalization.

\begin{conjecture}[Arratia, Bollob\'as and Sorkin
	{\cite{ABS}}]\label{conj:abs}
	There are constants
	\[
	\frac12=c_1>c_2>c_3>\cdots
	\]
	such that for every integer \(k\ge1\) there is an integer \(n_0(k)\)
	for which both of the following hold whenever \(n\ge n_0(k)\).
	\begin{enumerate}
		\item[\textup{(i)}]
		For each \(i\in\{1,\ldots,k\}\), there is a graph \(G_i\)
		of order \(n\) with \(p(G_i)=c_i\).
		
		\item[\textup{(ii)}]
		Every graph \(G\) of order \(n\) with \(p(G)\ge c_k\)
		satisfies \(p(G)\in\{c_1,\ldots,c_k\}\).
	\end{enumerate}
\end{conjecture}

We prove Conjecture~\ref{conj:abs} by determining all values of
\(p(G)\) greater than \(1/3\).

\begin{theorem}\label{thm:main}
	For every \(n\ge1\),
	\begin{equation}\label{eq:spectrum}
		\bigl\{p(G): |V(G)|=n,\ p(G)>1/3\bigr\}
		=\left\{\frac{1+2^{-r}}{3}: 1\le r\le n,\ r\ \text{odd}\right\}.
	\end{equation}
	The same equality holds if \(G\) is restricted to circle graphs.
	In each case the parameter \(r\) of an attaining graph is the rank
	of \(I+A(G)\) over \(\F\).
\end{theorem}

Theorem~\ref{thm:main} determines both the constants in
Conjecture~\ref{conj:abs} and the least order at which the \(k\)
largest distinct values of \(p(G)\) stabilize.

\begin{corollary}\label{cor:abs}
	The constants in Conjecture~\ref{conj:abs} are
	\[
	c_k=\frac{1+2^{-(2k-1)}}{3}\qquad(k\ge1).
	\]
	The \(k\) largest distinct values of \(q_G(1)\) on graphs of order
	\(n\) are \(2^n c_1,\ldots,2^n c_k\) precisely when \(n\ge2k-1\).
\end{corollary}

Since the constants \(c_k\) exhaust all values of \(p(G)\)
above \(1/3\) and decrease to \(1/3\), it follows that
\(1/3\) is the largest accumulation point of the set of
all values of \(p(G)\).

We next determine which graphs attain the values in
\eqref{eq:spectrum}. Our second main result gives a sharp upper
bound on \(p(G)\) for each fixed rank of \(I+A(G)\). The degree of
\(q_G\) determines whether equality holds. Let
\[
    J_s=\frac{2^s-(-1)^s}{3}\qquad(s\ge0)
\]
denote the Jacobsthal numbers.

\begin{theorem}\label{thm:gap}
	Let \(G\) be a graph of order \(n\ge1\) and let \(r=\rk(I+A(G))\). Then
	\begin{equation}\label{eq:gap}
		\begin{aligned}
			2^r p(G)&=J_r       &&\text{if }\deg q_G\le2,\\
			2^r p(G)&\le J_r-1  &&\text{if }\deg q_G\ge3.
		\end{aligned}
	\end{equation}
	The first case occurs for every \(1\le r\le n\).
\end{theorem}

In particular,
\[
    p(G)>\frac13
    \quad\Longleftrightarrow\quad
    \deg q_G\le2
    \quad\text{and}\quad
    \rk(I+A(G))\ \text{is odd}.
\]
We also give a structural characterization of the graphs attaining
the upper bound in Theorem~\ref{thm:gap}.

The proof rests on an averaging argument. In Section~\ref{sec:red}
we express \(2^r p(G)\) as an average over graphs on \(r\) vertices
whose degrees are all even. Each term counts the nonsingular
diagonal completions of the corresponding adjacency matrix.
In Section~\ref{sec:even} we show that, for \(r\ge3\), the cycle
\(C_r\) uniquely maximizes this count among such graphs. In
Section~\ref{sec:gap} we pair the terms to show that if one falls
short of the maximum, at least half of them do. This proves the
gap in Theorem~\ref{thm:gap} and leads to the description of the
equality cases. Section~\ref{sec:finish} contains the proofs of
Theorem~\ref{thm:main} and Corollary~\ref{cor:abs}. We also
determine the largest value of \(q_G(1)\) below \(2^n/3\) for
\(n\ge2\). In Section~\ref{sec:euler} we apply the result for
circle graphs to the enumeration of Euler circuits in directed
multigraphs of indegree and outdegree two.

\section{From principal submatrices to diagonal completions}\label{sec:red}

Unless otherwise specified, graphs are finite, simple and nonempty.
All matrices are over \(\F\), and \(\nu\) denotes nullity. For a graph
\(G\) of order \(n\), write
\[
    A=A(G),\qquad D=I_n+A,\qquad r=\rk D.
\]
For \(S\subseteq V(G)\), let \(A[S]\) be the corresponding principal
submatrix of \(A\). The expansion of Arratia, Bollob\'as and Sorkin
\cite[Corollary~10]{ABS2} gives
\begin{equation}\label{eq:null}
 q_G(1+t)=\sum_{S\subseteq V(G)}t^{\nu(A[S])}.
\end{equation}
In particular, \(q_G(1)\) counts nonsingular principal submatrices,
\(q_G(2)=2^n\), and \(\deg q_G=\max_S\nu(A[S])\).

\begin{lemma}\label{lem:bound}
For every \(G\) we have \(2^r p(G)\le J_r\), with equality if and
only if \(\deg q_G\le2\).
\end{lemma}
\begin{proof}
Write \(q_G(x)=\sum_{j\ge1}a_jx^j\). The pivot recurrence
\cite[Theorem~12]{ABS} gives nonnegative coefficients and zero
constant term, since an edgeless graph on \(m\ge1\) vertices has
polynomial \(x^m\). By Balister, Bollob\'as, Cutler and Pebody
\cite[Theorem~1]{BBCP}, \(q_G(-1)=(-1)^r2^{n-r}\). Hence
\[
 3q_G(1)\le \sum_{j\ge1}\bigl(2^j-(-1)^j\bigr)a_j
          =q_G(2)-q_G(-1)=3\cdot 2^{n-r}J_r.
\]
The weight \(2^j-(-1)^j\) equals \(3\) for \(j=1,2\) and is larger
for every \(j\ge3\).
\end{proof}

For odd \(r\) the upper bound on \(p(G)\) exceeds \(1/3\) by
\(1/(3\cdot 2^r)\). Integrality of \(q_G(1)\) only
places \(p(G)\) on a grid of spacing \(2^{-n}\), which is finer
than this gap when \(n-r\ge2\). We next express \(2^r p(G)\) as an
average of integers indexed by a binary vector space.

For a vector \(z\), let \(\Diag(z)\) denote the diagonal matrix with
diagonal \(z\). Write \(\diag M\) for the diagonal vector of a square
matrix \(M\). For a graph \(H\) of order \(s\) define
\[
 F_H(t)=\sum_{z\in\F^s}t^{\nu(A(H)+\Diag(z))},
 \qquad N(H)=F_H(0).
\]
Thus \(N(H)\) counts nonsingular diagonal completions of \(A(H)\).
In the notation of Feng, Guo and Yan \cite[Section~2.1]{FGY}, the
partial Petrial polynomial of \(H\) is
\(P_H^\times(u)=u^s F_H(1/u)\), by rank--nullity. In particular,
\(N(H)=[u^s]P_H^\times(u)\).
Call \(H\) \emph{even} if all its vertex degrees are even. We allow
an even graph to be disconnected.

Choose \(r\) coordinate vectors whose images form a basis of
\(\F^n/\ker D\). The symmetric form with matrix \(D\) induces a
nondegenerate form on this quotient, so the corresponding principal
submatrix \(B\) is nonsingular. After ordering these coordinates first
we have
\begin{equation}\label{eq:factor}
 D=L^{\tr}BL,\qquad L=[\,I_r\mid V\,],\qquad V=[\,v_1\ \cdots\ v_{n-r}\,],
\end{equation}
where the columns of \(L\) give the coordinates of the images of the
standard basis vectors. In particular, \(\diag B=\one\). Since
\(v_j^{\tr}Bv_j=1\), every \(v_j\) has odd weight.

\begin{lemma}\label{lem:reduce}
For \(y\in\F^{n-r}\), let \(H_y\) be the simple graph whose
adjacency matrix agrees off the diagonal with
\begin{equation}\label{eq:my}
 M_y=B^{-1}+\sum_{j=1}^{n-r}y_jv_jv_j^{\tr}.
\end{equation}
Every \(H_y\) is even, and
\begin{equation}\label{eq:avg}
 q_G(1+t)=\sum_{y\in\F^{n-r}} F_{H_y}(t),\qquad
 2^r p(G)=2^{-(n-r)}\sum_{y\in\F^{n-r}}N(H_y).
\end{equation}
\end{lemma}

\begin{proof}
For every nonsingular symmetric matrix \(C\) over \(\F\),
\begin{equation}\label{eq:diag}
              \diag(C^{-1})=C^{-1}\diag C .
\end{equation}
Indeed, \(w^{\tr}Cw=w^{\tr}\diag C\) for every \(w\). Taking
\(w=C^{-1}e_i\) proves the identity coordinatewise. In particular,
\(\diag(B^{-1})=B^{-1}\one\), so \(H_0\) is even. Adding
\(v_jv_j^{\tr}\) complements the subgraph induced by \(\supp v_j\).
This changes the degrees of its vertices by even integers because
\(|\supp v_j|\) is odd.

Let \(S\) have indicator vector \((x,y)\) in the order of
\eqref{eq:factor}, and put \(T=\Diag(\one_S)\). In the order
\(S,V(G)\setminus S\), the diagonal blocks of the block lower
triangular matrix \(I_n+DT\) are \(A[S]\) and an identity matrix.
For rectangular matrices \(P,Q\) of compatible sizes, \(P\) maps
\(\ker(I+QP)\) into \(\ker(I+PQ)\) and \(Q\) maps in the reverse
direction. These maps are inverse since \(QPw=w\) on the first
kernel and \(PQw=w\) on the second. Applying this with \(P=L^{\tr}\) and \(Q=BLT\)
gives
\begin{align*}
 \nu(A[S])&=\nu(I_n+DT)=\nu(I_r+BLTL^{\tr})\\
           &=\nu(B^{-1}+LTL^{\tr})=\nu(M_y+\Diag(x)).
\end{align*}
For fixed \(y\), varying \(x\) gives each diagonal completion of
\(A(H_y)\) exactly once. Summing in \eqref{eq:null} proves the first
identity in \eqref{eq:avg}. Set \(t=0\) and divide by \(2^{n-r}\)
to obtain the second.
\end{proof}

\section{Nonsingular completions of even graphs}\label{sec:even}

The rank distribution of the diagonal completions of a cycle was
computed by Safarji, O'Brien and Quinlan \cite[Theorem~3.5]{SOQ}.
Yu, Hao, Liu and Li \cite[Theorem~3.3]{YHLL} obtained the
corresponding partial Petrial polynomial for bouquets whose
intersection graph is a cycle. By the intersection graph description
in \cite[Proposition~5]{FGY}, these
formulas give
\[
 F_{C_s}(t)=J_s+2^{s-1}t+J_{s-1}t^2\qquad(s\ge3).
\]
We give an independent proof of \(N(C_s)=J_s\) and determine all
maximizers among even graphs by reversing the full-rank case of
Lemma~\ref{lem:reduce}.

\begin{proposition}\label{prop:even}
If \(H\) is even of order \(s\ge1\), then \(N(H)\) is odd and
\(N(H)\le J_s\). For \(s\ge3\), equality holds exactly when
\(H\cong C_s\). For \(s=1,2\) the unique even graph attains equality.
\end{proposition}
\begin{proof}
The determinant of \(A(H)+\Diag(z)\) is multilinear in \(z\), and
the coefficient of \(z_1\cdots z_s\) is \(1\). Summing over \(\F^s\)
annihilates every other monomial in \(\F\). Thus \(N(H)\) is odd.

Choose a nonsingular completion \(E\). Evenness gives
\(E\one=\diag E\), so \eqref{eq:diag} gives \(\diag(E^{-1})=\one\).
Let \(G\) be the simple graph with adjacency matrix \(I_s+E^{-1}\).
Here \(r=s\), \(B=E^{-1}\), and \(H_0=H\). Lemmas~\ref{lem:bound}
and~\ref{lem:reduce} yield \(N(H)=q_G(1)\le J_s\) and
\begin{equation}\label{eq:criterion}
 N(H)=J_s \quad\Longleftrightarrow\quad
 \nu(A(H)+\Diag(z))\le 2\quad\text{for every }z\in\F^s.
\end{equation}
For a cycle, the equations \(w_{i-1}+z_iw_i+w_{i+1}=0\), with
indices taken cyclically, determine a kernel vector \(w\) from
two consecutive entries. Thus a cycle attains equality.

We prove the converse by induction on \(s\). For \(s=1,2\) the only
even graph is edgeless and has one nonsingular completion. For
\(s=3\) the possibilities are the triangle and the edgeless graph,
and only the triangle attains \(J_3=3\). Suppose \(s\ge4\) and
\(N(H)=J_s\). An isolated vertex \(v\) would force its diagonal entry
to be \(1\) in every nonsingular completion, giving
\(N(H)=N(H-v)\le J_{s-1}<J_s\).

For each vertex \(v\), form \(H_v\) by complementing the subgraph
on the neighbors of \(v\) and then deleting \(v\). This graph is
even, since each neighbor loses one incident edge and has an odd
number of potential adjacencies toggled. Every completion of
\(A(H_v)\) is a Schur complement at \(v\) of a completion of \(A(H)\)
with diagonal entry \(1\) at \(v\). Indeed, if \(b\) records the
neighbors of \(v\), elimination adds \(bb^{\tr}\) to the remaining
block. Its diagonal changes from \(z\) to \(z+b\), a bijection on
\(\F^{s-1}\). This operation preserves nullity
(\ \cite[Definition~7 and Lemma~11]{FGY}).
By \eqref{eq:criterion} and induction,
\begin{equation}\label{eq:allcycles}
                      H_v\cong C_{s-1}\qquad\text{for every }v.
\end{equation}

A vertex \(w\) of degree at least four would have to be universal,
since otherwise its degree would be unchanged in \(H_v\) for a
nonneighbor \(v\). Two universal vertices are impossible, as
elimination at one would isolate the other. If \(w\) were the unique
universal vertex, all remaining vertices would have degree two.
Then \(H-w\) would be a perfect matching. Eliminating one endpoint
of a matching edge would isolate its partner, again contradicting
\eqref{eq:allcycles}. Hence \(H\) is \(2\)-regular. It is connected,
since the operation at \(v\) cannot join distinct components and no
component is a singleton. This proves \(H\cong C_s\).
\end{proof}

\begin{remark}
The recurrence of Feng, Guo and Yan \cite[Theorem~14]{FGY} also yields
the upper bound in Proposition~\ref{prop:even}. For an edge \(uv\) of
an even graph \(H\), reversing the rank polynomials gives
\[
 F_H(t)=F_{H_u}(t)+F_{H^0_{u,v}}(t)+F_{H^1_{u,v}}(t),
\]
where \(H_u\) is as above and the other two graphs are the auxiliary
graphs of \cite[Section~3]{FGY}. All three graphs are even. Indeed,
let \(W=V(H)\setminus\{u,v\}\), let \(R=A(H[W])\), and let \(a,b\)
record the neighbors in \(W\) of \(u,v\), respectively. Then
\(R\one=a+b\) and \(a^{\tr}\one=b^{\tr}\one=1\). The two auxiliary
adjacency matrices are
\[
 R_0=R+ab^{\tr}+ba^{\tr},\qquad
 R_1=R_0+aa^{\tr}+\Diag(a),
\]
by the Schur complements in the proof of \cite[Theorem~14]{FGY}.
Both matrices have zero row sums. Since \(s\ge3\) whenever an even
graph has an edge, induction at \(t=0\), starting with the edgeless
graphs, gives \(N(H)\le J_{s-1}+2J_{s-2}=J_s\).
\end{remark}

\section{The gap and the equality cases}\label{sec:gap}

The Jacobsthal numbers \(J_s\) are odd for \(s\ge1\). By
Proposition~\ref{prop:even}, every term in the average
\eqref{eq:avg} is also odd. Thus any term below \(J_r\) is at most
\(J_r-2\). We show that if one term falls short of \(J_r\), at least
half of the terms do.

\begin{lemma}\label{lem:toggle}
Let \(C\) be a cycle of order \(r\ge3\). If complementing the subgraph
induced by a set \(U\) of at least two vertices produces another
cycle on the same vertex set, then \(r=5\) and \(U=V(C)\).
Conversely, the complement of a \(5\)-cycle is a \(5\)-cycle.
\end{lemma}
\begin{proof}
Put \(h=|U|\). At each vertex of \(U\), the internal degree \(d\)
changes to \(h-1-d\) and the external degree is unchanged. Thus
\(d=(h-1)/2\le2\). For \(h=3\) this would give a \(1\)-regular
graph on three vertices. For \(h=5\) there are no edges leaving
\(U\), so connectedness gives \(U=V(C)\). These exhaust the
possibilities, and the converse is immediate.
\end{proof}

\begin{proposition}\label{prop:structure}
Use any factorization \eqref{eq:factor} obtained from a nonsingular
principal submatrix of order \(r\). For \(r\ge3\), we have
\(2^r p(G)=J_r\) if and only if both of the following hold.
\begin{enumerate}
\item[\textup{(i)}] Clearing the diagonal of \(B^{-1}\) gives the
adjacency matrix of a cycle.
\item[\textup{(ii)}] Every column of \(V\) is a standard basis vector,
except that the all-ones column is also allowed when \(r=5\).
\end{enumerate}
For \(r=1\) the graph is complete, and for \(r=2\) it is a disjoint
union of two nonempty cliques. Both cases give equality.
\end{proposition}

\begin{proof}[Proof of Proposition~\ref{prop:structure} and Theorem~\ref{thm:gap}]
When \(r\le2\), every column of \(L\) has weight one, and the only
nonsingular symmetric matrix \(B\) of this order with unit diagonal
is \(I_r\). The description and equality follow from
\eqref{eq:factor} and Proposition~\ref{prop:even}.

Suppose \(r\ge3\). If a column \(v_j\) violates \textup{(ii)}, pair
each \(y\) with \(y+e_j\). By \eqref{eq:my} the two graphs differ
by complementation on \(\supp v_j\). Lemma~\ref{lem:toggle} shows
that at most one is a cycle. Proposition~\ref{prop:even} and parity
therefore give
\[
 N(H_y)+N(H_{y+e_j})\le J_r+(J_r-2).
\]
Averaging over the pairs gives \(2^r p(G)\le J_r-1\).

If \textup{(ii)} holds, the unit columns have no effect on the
off-diagonal entries. At rank five each all-ones column complements
the entire graph. Since complementation is an involution preserving
the class of \(5\)-cycles, either all \(H_y\) are cycles or none are.
The first alternative is equivalent to \textup{(i)} and gives
\(2^r p(G)=J_r\). The other gives \(2^r p(G)\le J_r-2\).
Together with Lemma~\ref{lem:bound} this proves the gap in \eqref{eq:gap}.

For existence at any \(r\ge3\), take a nonsingular completion \(E\)
of \(A(C_r)\), available by Proposition~\ref{prop:even}. Set
\(B=E^{-1}\) and take \(n-r\) unit columns for \(V\). As in the
proof of that proposition, \(\diag B=\one\). Thus \(L^{\tr}BL\)
has unit diagonal and rank \(r\), and adding \(I_n\) gives the
adjacency matrix of the required graph. The small ranks follow
from the clique descriptions.
\end{proof}

Equal columns of \(L\) correspond precisely to vertices with the
same closed neighborhood, since \(L^{\tr}B\) is injective. Hence
the multiplicities of the columns in Proposition~\ref{prop:structure}
amount to replacing vertices by nonempty cliques. This operation
preserves \(p(G)\) \cite[Proposition~38]{ABS}. For \(r\ge3\) with
\(r\ne5\), every graph attaining equality is therefore obtained from
a graph on \(r\) vertices by such replacements. At rank five the
all-ones column allows a sixth distinct closed neighborhood.

For \(r\ge3\) the entire polynomial at equality is determined by
\(n\) and \(r\). Solving for its two coefficients from \(q_G(1)\) and
\(q_G(2)\) gives
\[
            q_G(x)=2^{n-r}\bigl(2J_{r-2}x+J_{r-1}x^2\bigr).
\]

\begin{example}\label{ex:wheel}
The exception at rank five is necessary. Set \(B=I_5+A(C_5)\).
Direct multiplication gives \(B^{-1}=I_5+A(\overline{C_5})\).
Taking \(L=[\,I_5\mid\one\,]\) adds a universal vertex to the cycle
because \(B\one=\one\). The resulting wheel has polynomial
\(12x+10x^2\) and six distinct closed neighborhoods. In particular,
it cannot be obtained by replacing vertices of a five-vertex graph
by cliques.
\end{example}

The equality cases also explain a difficulty with the assertion
about two-term polynomials in \cite[Proposition~55]{ABS}.
Already \(q_{C_5}(x)=6x+5x^2\), as recorded in
\cite[Section~9.1]{ABS}. Yet \(C_5\) has five distinct closed
neighborhoods, whereas replacing the vertices of a path of length
two or three by cliques gives at most four. The proof of
Proposition~\ref{prop:structure} is independent of that assertion.

\section{Proofs of the main results}\label{sec:finish}

A circle graph is the intersection graph of chords with distinct
endpoints on a circle. Equivalently, it is the interlace graph of a
cyclic word in which each letter occurs twice. Two letters are
adjacent when their occurrences alternate.

\begin{proof}[Proof of Theorem~\ref{thm:main}]
If \(r\) is even, Lemma~\ref{lem:bound} gives
\(2^r p(G)\le(2^r-1)/3\). If \(r\) is odd and \(\deg q_G\ge3\),
Theorem~\ref{thm:gap} gives \(2^r p(G)\le(2^r-2)/3\).
Consequently
\begin{equation*}
 p(G)>1/3\quad\Longleftrightarrow\quad
 r\ \text{is odd and }\deg q_G\le2.
\end{equation*}
In this case \(p(G)=J_r/2^r\). The existence assertion of
Theorem~\ref{thm:gap} proves \eqref{eq:spectrum} for all simple graphs.

We construct a circle graph for each value. For \(r=1\) take \(K_n\), represented by two identical lists.
For \(r=2m+1\ge3\), concatenate the two lists
\[
 (0,1,2,\ldots,2m)
 \qquad\text{and}\qquad
 (0,2,4,\ldots,2m,1,3,\ldots,2m-1).
\]
Let \(G_r\) be the interlace graph of this word and put
\(B=I_r+A(G_r)\). Two distinct letters are adjacent precisely when
they occur in the same order in both lists. Thus row \(0\) of \(B\)
is all ones. For \(1\le a\le m\), row \(2a\) contains all even
indices and the odd indices greater than \(2a\) in its support,
whereas row \(2a-1\) contains all odd indices and the even indices
less than \(2a-1\).

Writing \(b_i\) for row \(i\) and taking subscripts modulo \(r\), we
obtain
\[
 b_{i-1}+b_{i+1}=e_i^{\tr}\quad(1\le i\le 2m),\qquad
 b_{2m}+b_0+b_1=e_0^{\tr}.
\]
In other words, \((A(C_r)+e_0e_0^{\tr})B=I_r\), where the cycle is
in the natural cyclic order. Proposition~\ref{prop:structure} gives
\(p(G_r)=J_r/2^r\). To reach order \(n\), replace both occurrences
of one letter by the same ordered list of \(n-r+1\) fresh letters.
This replaces that vertex by a clique and preserves the probability
by \cite[Proposition~38]{ABS}.
\end{proof}

\begin{proof}[Proof of Corollary~\ref{cor:abs}]
Taking \(r=2i-1\) in \eqref{eq:spectrum}, we find that the distinct
values of \(p(G)\) greater than \(1/3\) on graphs of order \(n\), in
strictly decreasing order, are
\[
    c_i=\frac{1+2^{-(2i-1)}}{3},
    \qquad 1\le i\le \lceil n/2\rceil.
\]
If \(n\ge2k-1\), then \(\lceil n/2\rceil\ge k\). Since
\(q_G(1)=2^n p(G)\), the \(k\) largest distinct values of \(q_G(1)\)
are therefore \(2^n c_1,\ldots,2^n c_k\).

Conversely, we have
\[
    c_k=\frac{2^{2k-1}+1}{3\cdot 2^{2k-1}}.
\]
Since \(2^{2k-1}\equiv-1\pmod 3\), the number \((2^{2k-1}+1)/3\)
is an odd integer. Thus the denominator of \(c_k\) in lowest terms
is \(2^{2k-1}\). If \(2^n c_k\) is attained by a graph of order
\(n\), it must be an integer, which forces \(n\ge2k-1\).
\end{proof}

We next determine the largest count below \(2^n/3\).
\begin{corollary}\label{cor:lower}
For \(n\ge2\), the largest value of \(q_G(1)\) below \(2^n/3\) is
\(\lfloor 2^n/3\rfloor\). It is attained exactly when
\(\deg q_G\le2\) and \(r=2\lfloor n/2\rfloor\).
\end{corollary}
\begin{proof}
Put \(\delta=2^n-3q_G(1)>0\). At equality in Lemma~\ref{lem:bound},
\(r\) is even and \(\delta=2^{n-r}\). Taking the largest possible
even \(r\) gives \(\delta=1\) for even \(n\) and \(\delta=2\) for
odd \(n\). Both are attainable by Theorem~\ref{thm:gap}.
In the strict case, \eqref{eq:gap} gives
\(\delta\ge(3+(-1)^r)2^{n-r}\). This is at least four unless
\(r=n\) is odd. In that case \eqref{eq:avg} has a single term,
so parity gives \(q_G(1)\le J_n-2\) and \(\delta\ge5\).
\end{proof}

\section{Euler circuits}\label{sec:euler}

Let \(\Gamma\) be a weakly connected directed multigraph on \(n\) vertices
with indegree and outdegree two at every vertex. Loops are allowed
and arcs are distinguished. Write \(e(\Gamma)\) for the number of Euler
circuits up to cyclic rotation. Of the \(2^n\) ways to pair incoming
arcs with outgoing arcs locally, exactly \(e(\Gamma)\) give a single
circuit. Reading the tails of the arcs in circuit order gives a
double occurrence word with interlace graph \(G\), and
\(e(\Gamma)=q_G(1)\) by \cite[Theorem~24]{ABS}. Conversely, any double
occurrence word gives such a digraph by drawing an arc from each
letter to the next, including the last to the first.

\begin{corollary}\label{cor:digraph}
The distinct values of \(e(\Gamma)\) greater than \(2^n/3\) are precisely
\((2^n+2^{n-r})/3\) for odd \(r\) with \(1\le r\le n\).
\end{corollary}
\begin{proof}
Apply the circle graph assertion of Theorem~\ref{thm:main} to the
two constructions above.
\end{proof}

For odd \(r\ge3\), read each list in the proof of
Theorem~\ref{thm:main} cyclically, returning to \(0\) after its last
entry. The two lists traverse the arcs of steps \(1\) and \(2\),
respectively, on \(\mathbb Z/r\mathbb Z\). Lonc, Parol and
Wojciechowski \cite{LPW} proved that \(J_r\) is the maximum number
of spanning trees directed towards a fixed root in a directed
circulant of order \(r\) and outdegree two. By the BEST theorem
\cite[Theorem~4]{ABCS}, this tree count equals the Euler circuit
count. Indeed, fixing the first arc at the root selects one
representative of each cyclic circuit, and each factorial in the
BEST formula is \((2-1)!=1\). Corollary~\ref{cor:digraph} determines all counts
above the threshold for arbitrary \(\Gamma\).

The wheel in Example~\ref{ex:wheel} shows that the circle graph
restriction does change the set of attaining graphs. A chord
representing its universal vertex would split the circle into two
arcs, each containing one endpoint of every remaining chord. In
cyclic order, two of the remaining chords cross precisely when their
endpoints occur in the same order on both arcs. Orient each crossing
edge according to the order on the first arc. This gives a transitive
orientation of \(C_5\), which is impossible since in a triangle-free
graph such an orientation makes each vertex a source or a sink.

\section*{Declarations}
\noindent\textbf{Use of AI tools.}
The authors used OpenAI's ChatGPT to help develop and check the
proofs of the main results. They also used it to search the
literature, examine small cases, and draft and revise the
manuscript. All authors take full responsibility for the
mathematical content and correctness of this paper.

\section*{Acknowledgements} 
This work is supported by NSFC (No. 12471326).

\end{document}